\documentclass[a4paper, 11pt, oneside, onecolumn,sort&compress]{elsarticle}
\usepackage{amssymb}
\usepackage{mathrsfs}
\usepackage{amsfonts}
\usepackage{amsmath, amsthm, txfonts}
\usepackage[title]{appendix}
\usepackage[T1]{fontenc}
\usepackage{syntonly}
\usepackage{color}
\usepackage{xcolor}
\usepackage{mathtools}
\usepackage{amsmath, amssymb}
\allowdisplaybreaks[2]

\newtheorem{theorem}{Theorem}[section]
\newtheorem{lemma}{Lemma}[section]

\newtheorem{definition}{Definition}[section]

\numberwithin{equation}{section}

\makeatletter
\def\ps@pprintTitle{%
    \let\@oddhead\@empty
    \let\@evenhead\@empty
    \let\@oddfoot\@empty
    \let\@evenfoot\@oddfoot}
\makeatother

\begin{document}
	\begin{frontmatter}
\title{\textbf{Blow-up, extinction and non-extinction of solutions to a doubly nonlinear diffusion equation with a nonlocal source term}}

        \author {Tingfu Feng\corref{cor2}}
		\ead{fengtingfu@kmu.edu.cn}
		\cortext[cor2]{Corresponding author.}

        \author {Huan Meng}
		\ead{huanmeng0415@163.com}

        \author {Ruixi Li}
		\ead{ruixili0321@163.com}

		\address{Department of Mathematics, Kunming University, Kunming, Yunnan, 650214, China}
		
		\begin{abstract}
This paper is devoted to the study of a doubly nonlinear diffusion equation with a nonlocal source term. Novel threshold results are established to determine whether solutions in finite time undergo blow-up, extinction, or non-extinction under appropriate conditions.
We not only derive the finite-time blow-up of  solutions with arbitrary initial energy, but also establish the upper bound for the blow-up time.
Furthermore, the upper and lower bounds for the extinction time are derived via energy estimates and ordinary differential inequalities. Specifically, decay estimates are provided for solutions as they approach zero.

\end{abstract}
	\end{frontmatter}

\section{Introduction}

We consider a doubly nonlinear diffusion equation with a nonlocal source term
\begin{align}\label{eq1.1}
\left\{ {\begin{array}{*{20}{c}}
{{{\left( {{v^{\frac{1}{m}}}} \right)}_t} + {\Delta ^2}v - \textrm{div}\left( {{{\left| {\nabla v} \right|}^{p - 2}}\nabla v} \right) = {{\left| v \right|}^{\frac{{q - 1}}{m}}} - \frac{1}{{\left| \Omega  \right|}}\int_\Omega  {{{\left| v \right|}^{\frac{{q - 1}}{m}}}dx,} }&{x \in \Omega ,}&{t > 0,}\\
{\frac{{\partial v}}{{\partial \eta }} = \frac{{\partial \Delta v}}{{\partial \eta }} = 0,}&{x \in \partial \Omega ,}&{t > 0,}\\
{v\left( {x,0} \right) = {v_0}\left( x \right),}&{x \in \Omega ,}&{}
\end{array}} \right.
\end{align}
where $\Omega\subset\mathbb{R}^{N}(N>2)$ is a bounded domain with smooth boundary $\partial\Omega$, and $\eta$ denotes the unit outward normal vector on $\partial\Omega$. The spatial variable is $x=(x_{1},x_{2},\dots,x_{N})$, with Euclidean norm $|x|=\sqrt{x_{1}^{2}+x_{2}^{2}+\dots+x_{N}^{2}}$.
 The parameters satisfy $\frac{1}{m} > 0$ and $m \ne 1$,  $p>1$, and $q>0$, with the cases $\frac{1}{m}<p-1$, $\frac{1}{m}=p-1$, and $\frac{1}{m}>p-1$ corresponding to slow, linear, and fast diffusion, respectively.
The initial data $v_{0}\in H^{2}(\Omega)$ satisfies $\int_{\Omega}v_{0}^{\frac{1}{m}}(x)dx=0$ and $v_{0}(x)\not\equiv0$.
In what follows, we review some key results concerning \eqref{eq1.1}.
\begin{itemize}
\item
When \(v = {u^m}\), \eqref{eq1.1} reduces to a fourth-order quasilinear porous medium equation with nonlocal source term
\[
u_t + \Delta^2 u^m - \operatorname{div}\left(|\nabla u^m|^{p-2}\nabla u^m\right)
= |u|^{q-1} - \frac{1}{|\Omega|}\int_\Omega |u|^{q-1}\,dx,
\]
which arises in numerous physical applications. For the one-dimensional fourth-order quasilinear porous medium equation with a source term
\[u_{t}+(u^{m})_{xxxx}=|u|^{q-1}u,\]
Galaktionov, Mitidieri and Pohozaev \cite{Galaktionov2014} pointed out that the global nonexistence results have been known since the beginning of the 1980s (see also \cite{Galaktionov1982}). The authors have specifically studied the blow-up behavior for the one-dimensional fourth-order quasilinear porous medium equation with a source term when $m > 0$ and $q > 1$. However, blow-up phenomena and their corresponding mathematical analysis in the higher-dimensional case remain unknown and are clearly more involved.
One of the purposes of this paper is to extend the results obtained in the case without the high-dimensional \emph{p}-Laplace porous media diffusion \(\textrm{div}\left( {{{\left| {\nabla {u^m}} \right|}^{p - 2}}\nabla {u^m}} \right)\) (see  Vázquez \cite{Galaktionov1982},  Yin \cite{Yin2009}) to a more general case.

\item
When \(m=1\), \eqref{eq1.1} reduces to a thin-film equation with \(p\)-Laplace term and nonlocal source term
\begin{equation}\label{eq1.2}
v_t + \Delta^2 v - \operatorname{div}\left(|\nabla v|^{p-2}\nabla v\right)
= |v|^{q-1} - \frac{1}{|\Omega|}\int_\Omega |v|^{q-1}\,dx,
\end{equation}
which can be used to describe the evolution of epitaxial growth in nanoscale thin films \cite{Zangwill1996,Schulze1999,Johnson1994,Ortiz1999}.
Assume that $p$ and $q$ satisfy
\[1<p<\begin{cases}+\infty,& \text{if } N\le2,\\ \frac{2N}{N-2},& \text{if } N>2,\end{cases}\ \qquad  \max\{2,p\}<q<\begin{cases}+\infty,& \text{if } N\le4,\\ \frac{2N}{N-4},& \text{if } N>4.\end{cases}\]
Zhou \cite{Zhou2018}, using Levine's concavity method \cite{Levine1973}, proved the existence of weak solutions to \eqref{eq1.2} that blow up in finite time $T_{\max}<+\infty$ with arbitrary initial energy $J(v_{0})$. Moreover, the author obtained upper bounds for the blow-up time $T_{\max}$ as follows
\begin{equation}\label{eq1.3}
T_{\max} \le
\begin{cases}
\dfrac{\|v_0\|_2^2}{(2-q)qJ(v_0)}, & J(v_0) < 0,\\[10pt]
\dfrac{8q\|v_0\|_2^2}{(q-2)^2\left[(q-2)\lambda_N^2\|v_0\|_2^2 - 2qJ(v_0)\right]}, & 0 \le J(v_0) < \dfrac{q-2}{2q}\lambda_N^2\|v_0\|_2^2,
\end{cases}
\end{equation}
where the initial value $v_{0}\in H_{N}^{2}(\Omega)$ and $\lambda_{N}>0$ is the first nontrivial eigenvalue of $-\Delta$ in $\Omega$ with homogeneous Neumann boundary condition. These results concerning the finite-time blow-up of weak solutions generalize previous studies on \eqref{eq1.2} (see also  \cite{Dong2017,Sun2018,Li2016}).
For more studies regarding parabolic equations with nonlocal source term $|v|^{q-1} - \frac{1}{|\Omega|}\int_\Omega |v|^{q-1}\,dx$, there is extensive literature available, we refer to \cite{ElSoufi2007,Kiwan2008,Qu2014,Guo2015,Baghaei2022,Khelghati2021,Xu2020,Guo2022}.
\end{itemize}
Tsutsumi \cite{Tsutsumi1988} considered the doubly nonlinear degenerate parabolic equation with absorption
\begin{equation}\label{eq1.4}
(v^{q})_{t}-\text{div}(|\nabla v|^{p-2}\nabla v)+\lambda v^{\gamma}=0,
\end{equation}
where $p-1>q$ is the slow diffusion case, $p-1=q$ is the linear diffusion case, and $p-1<q$ is the fast diffusion case.
In the slow diffusion case, the authors not only established the existence, uniqueness, regularity, and large-time behavior of weak solutions with $v_{0}^{q}\in L^{1}(\Omega)$, but also showed that finite-time extinction occurs when the absorption term $\lambda v^{\gamma}$ is dominant. Without the absorption term $\lambda v^{\gamma}$, \eqref{eq1.4} reduces to the doubly nonlinear degenerate parabolic equation
\[(v^{q})_{t}-\text{div}(|\nabla v|^{p-2}\nabla v)=0.\]
For $p-1=q$, using Moser's approach \cite{Moser1964} and a parabolic version of the John-Nirenberg lemma \cite{Fabes1985}, Trudinger \cite{Trudinger1968} established a Harnack inequality for nonnegative weak solutions.
Subsequently, Kinnunen and Kuusi \cite{Kinnunen2007} provided a relatively simple and transparent proof of the Harnack inequality. They also considered the case where the Lebesgue measure is replaced by a doubling Borel measure supporting a Poincar\'{e} inequality. Recently, extensive research has been devoted to the existence and regularity of non-negative weak solutions in the super-critical fast diffusion regime $0<p-1<q<\frac{N(p-1)}{(N-p)_{+}}$. B\"{o}gelein et al. \cite{Bogelein2026} derived an intrinsic Harnack inequality. Gianazza and Jesus \cite{Gianazza2025} established proper Carleson estimates when solutions vanish continuously on the Lipschitz boundary, and further derived both a power-like decay behavior of the boundary and a boundary Harnack inequality.

Recently, via a nonlinear version of the minimizing movement method, Sch\"{a}tzler \cite{Schatzler2021} proved the existence of non-negative variational solutions for the obstacle problem associated with the degenerate doubly nonlinear equation \[\partial_{t}(b(v))-\text{div}(Df(Dv))=0,\]
where $b:\mathbb{R}_{\ge0}\rightarrow\mathbb{R}_{\ge0}$ is increasing, piecewise $C^{1}$, and satisfies a polynomial growth condition, while $f:\mathbb{R}^{N}\rightarrow\mathbb{R}_{\ge0}$ is convex and fulfills a standard \emph{p}-growth condition.
B\"{o}gelein, Duzaar, Marcellini, and Scheven \cite{Bogelein2018} proved the existence of nonnegative variational solutions to the Cauchy-Dirichlet problem with time-independent boundary values. Their approach employs a nonlinear version of the method of minimizing movements for the equation \[\partial_{t}b(v)-\text{div}(D_{\xi}f(x,v,Dv))=-D_{v}f(x,v,Dv),\]
where $b:\mathbb{R}_{\ge0}\rightarrow\mathbb{R}_{\ge0}$ is continuous, piecewise $C^{1}$, and satisfies a polynomial growth condition, with $b(0)=0$. Moreover, $(v,\xi)\mapsto f(x,v,\xi)$ is convex for a.e. $x\in\Omega$, and $f$ satisfies a coercivity condition but not necessarily a growth condition.
For a more general class of doubly nonlinear parabolic equations without absorption
\[(v^{q})_{t}-\text{div}\textbf{A}(x,t,v,Dv)=0,\]
where $\textbf{A}(x,t,v,Dv)$ is a Carath\'{e}odory function satisfying the standard structure conditions.
Moring and Sch\"{a}tzler \cite{Moring2022} recently established that signed weak solutions to parabolic obstacle problems are locally H\"{o}lder continuous, provided that the obstacle itself is H\"{o}lder continuous. While Strunk \cite{Strunk2025} focused on the local gradient regularity of non-negative weak solutions, Moring and Sch\"{a}tzler \cite{Moring2022} extended the regularity theory to signed weak solutions in the context of obstacle problems. We also refer to the earlier work of Ivanov \cite{Ivanov1997}, who established H\"{o}lder regularity and existence results for general doubly nonlinear parabolic equations with structure conditions of $(p, q)$-Laplace type, including the prototypical equation.

\section*{Challenges and main results}
Much less is known regarding the doubly nonlinear diffusion equation \eqref{eq1.1} with a nonlocal source term. In particular, finite-time blow-up of solutions with initial energy at an arbitrary level has been established only in the case $m=1$, as shown by Zhou \cite {Zhou2018}. However, no analogous results are available for the case $m\ne1$ owing to the complexity introduced by the doubly nonlinear diffusion.
\subsection{Finite-time blow-up in the doubly nonlinear case $m\ne1$.}
 Assume that $p$, $q$ and $m$ satisfy $q>2$ with $q-1>\max\{m,m(p-1)\}$. We prove the existence of weak solutions to \eqref{eq1.1} with arbitrary initial energy $J(v_{0})$ that blow up in finite time $T_{\max}<+\infty$. Moreover, we obtain the following upper bounds for the finite time
\[
T_{\max} \le \begin{cases}
\dfrac{\left\| v_0^{\frac{1+m}{2m}} \right\|_2^2}{(2-q)J(v_0)}, & J(v_0) < 0,\\[10pt]
\dfrac{2m(2q+m-3)\left\| v_0^{\frac{1+m}{2m}} \right\|_2^2}{(q-2)^2(m+q-1)\left[\frac{1}{A}\left\| v_0^{\frac{1+m}{2m}} \right\|_2^2 - J(v_0)\right]}, & 0 < J(v_0) < \frac{1}{A}\left\| v_0^{\frac{1+m}{2m}} \right\|_2^2.
\end{cases}
\]
This compares with the prior work of Zhou \cite{Zhou2018} for the case $m=1$ (see also \eqref{eq1.3}).
\begin{itemize}
\item If $q>\max\{2,p\}$ and $J(v_0)<0$, then the upper bound for the blow-up time is
    \[
    T_{\max} \le \frac{\|v_0\|_2^2}{(2-q)J(v_0)},
    \]
    which coincides with that in Zhou's work \cite{Zhou2018}.
\item If $q>\max\{2,p\}$ and $0<J(v_0)<\frac{1}{A}\|v_0\|_2^2$, then the upper bound for the blow-up time is
    \[
    T_{\max} \le \frac{4(q-1)\|v_0\|_2^2}{(q-2)^2 q\left[\frac{1}{A}\|v_0\|_2^2 - J(v_0)\right]}.
    \]
    Note that by choosing $\frac{1}{A}=\frac{q-2}{2q}\lambda_N^2$, we obtain an upper bound for $T_{\max}$ that is smaller than that in Zhou's work \cite {Zhou2018}; hence our estimate is sharper.
\end{itemize}

\subsection{Finite-time extinction and non-extinction in the doubly nonlinear case $m\ne1$.}
Our main results concerning extinction and non-extinction for the doubly nonlinear case $m\ne1$ are summarized as follows. Provided that the initial value $v_0$ satisfies certain conditions, we derive:

\begin{itemize}
\item an upper bound for the extinction rate when $1-m<q<2$;
    \item a lower bound for the extinction rate when $1-m<q<2<p$ and $q-1<m(p-1)$;
    \item a non-extinction criterion when $p\ge2$, $1-m<q<2$ and $q-1\le m(p-1)$.
\end{itemize}

In summary, the main contributions of this paper are threefold. First, we extend the finite-time blow-up results from the case $m=1$ to the general doubly nonlinear case $m\ne1$, covering arbitrary initial energy levels. Second, we provide, for the first time, a complete characterization of the extinction and non-extinction phenomena in terms of explicit upper and lower bounds for the extinction rate under different parameter regimes. Third, we establish sharp comparisons with the existence results of Zhou \cite{Zhou2018}, demonstrating that our estimates are sharper in certain parameter ranges. These results fill a gap in the existing literature, where such extinction estimates have not been previously addressed.

This paper is structured as follows. Section 2 presents the necessary notations, definitions, and lemmas. Section 3 is devoted to the blow-up of weak solutions with arbitrary initial energy, including the estimates of the upper bound for the blow-up time. Finally, Section 4 introduces novel threshold criteria for the extinction and non-extinction phenomena of weak solutions.

\section{Preliminaries} % 修正拼写：Perliminaries -> Preliminaries
Following \cite{King2003}, we define the Hilbert space  $H_N^2\left( \Omega  \right)$ by
\[H_N^2\left( \Omega  \right): = \left\{ {v \in {H^2}\left( \Omega  \right):{{\left. {\frac{{\partial v}}{{\partial \eta }}} \right|}_{\partial \Omega }} = 0,\int_\Omega  {vdx = 0} } \right\}.\]
Subsequently, we also define the following two positive optimal constants
% 公式 (1.1)
\begin{equation}\label{eq 2-1}
\frac{1}{B_1} := \inf_{v \in H_N^2(\Omega)\setminus \{0\}} \frac{\|\nabla v(t)\|_p^p}{\|v^{\frac{m+1}{2m}}(t)\|_2^2}, \quad
\frac{1}{B_2} := \inf_{v \in H_N^2(\Omega)\setminus \{0\}} \frac{\|\Delta v(t)\|_2^2}{\|v^{\frac{m+1}{2m}}(t)\|_2^2},
\end{equation}
and the following two functions
% 公式 (1.2)
\begin{equation}\label{eq 2-2}
\psi(t) := \frac{1}{1+m} \|v^{\frac{1+m}{2m}}(t)\|_2^2,
\end{equation}
\begin{equation}\label{eq 2-3}
\phi(t) := \|v^{\frac{1+m}{2m}}(t)\|_2^2.
\end{equation}

As in \cite{Sun2018}, we introduce the energy functional $J(v(t))$ and the Nehari functional $I(v(t))$, associated with problem \eqref{eq1.1}, as follows
\begin{equation}\label{eq 2-4}
J(v(t)) = \frac{1}{2}\|\Delta v(t)\|_2^2 + \frac{1}{p}\|\nabla v(t)\|_p^p - \frac{m}{m+q-1}\|v(t)\|_{\frac{m+q-1}{m}}^{\frac{m+q-1}{m}},
\end{equation}
\begin{equation}\label{eq 2-5}
I(v(t)) = \|\Delta v(t)\|_2^2 + \|\nabla v(t)\|_p^p - \|v(t)\|_{\frac{m+q-1}{m}}^{\frac{m+q-1}{m}}.
\end{equation}
The continuity of the functionals $J(v(t))$ and $I(v(t))$ is readily observed. Furthermore, from \eqref{eq 2-4} and \eqref{eq 2-5}, a direct computation yields the following two equivalent relations
\begin{align}\label{eq 2-6}
J(v(t)) = \frac{1}{p}I(v(t)) + \frac{p-2}{2p}\|\Delta v(t)\|_2^2 + \frac{(q-1) - m(p-1)}{p(m+q-1)}\|v(t)\|_{\frac{m+q-1}{m}}^{\frac{m+q-1}{m}}
\end{align}
or
\begin{align}\label{eq 2-7}
J(v(t)) = \frac{m}{m+q-1}I(v(t)) + \frac{q-m-1}{2(m+q-1)}\|\Delta v(t)\|_2^2 + \frac{m+q-1-pm}{p(m+q-1)}\|\nabla v(t)\|_p^p.
\end{align}

\begin{definition}\label{def.2-1}
A function $v = v(x,t)$ is called a weak solution of problem \eqref{eq1.1} on $\Omega \times [0,T)$ if $v \in L^\infty(0,T;H_N^2(\Omega))$, $(v^{\frac{1}{m}})_t \in L^2(0,T;L^2(\Omega))$, $v(x,0) = v_0$, and for all $\varphi \in L^2(0,T;H_N^2(\Omega))$,
\[
\int_0^t \int_\Omega \left[ (v^{\frac{1}{m}})_\tau \varphi + \Delta v\Delta \varphi + |\nabla v|^{p-2}\nabla v\nabla \varphi - \left(|v|^{\frac{q-1}{m}} - \frac{1}{|\Omega|}\int_\Omega |v|^{\frac{q-1}{m}}dx \right)\varphi \right] dxd\tau = 0.
\]
Furthermore, the weak solution satisfies the following energy equality
\begin{align}\label{eq 2-8}
\frac{{4m}}{{{{\left( {1 + m} \right)}^2}}}\int_0^t {\left\| {{{\left( {{v^{\frac{{1 + m}}{{2m}}}}\left( \tau  \right)} \right)}_\tau }} \right\|} _2^2d\tau  + J\left( {v\left( t \right)} \right) = J\left( {{v_0}} \right),
\end{align}
where $\int_0^t \|(v^{\frac{1+m}{2m}}(\tau))_\tau\|_2^2 d\tau < +\infty$ for $0 < t < T$.
\end{definition}

%%%%%%%%%%%%%%%%%%%%%%%%%%%%%%%%%%%%%%%%%%%%%%%%%%%%%%%%%%%%%%%%%%%%%%%%%%%%%%%%%%%%%%%%%%%%%%%%%
\begin{lemma}\label{Lem.2-1} (\cite{Guo2015})
Suppose that $\theta  > 0$, $\alpha  > 0$, $\beta  > 0$ and $\mu \left( t \right)$ is a non-negative and absolutely continuous function satisfying
\[\mu '\left( t \right) + \alpha {\mu ^\theta }\left( t \right) \ge \beta ,\]
then for $0 < t < +\infty$, it holds
\[\mu \left( t \right) \ge \min \left\{ {\mu \left( 0 \right),{{\left( {\frac{\beta }{\alpha }} \right)}^{\frac{1}{\theta }}}} \right\}.\]
\end{lemma}

%%% ---------------------------------------------------%%% ---------------------------------------------------
\section{Blow-up of solutions in finite time}

In this section, we not only derive the finite-time blow-up of weak solutions with arbitrary initial energy, but also establish the upper bound for the blow-up time under appropriate conditions.

We first obtain the finite-time blow-up of weak solutions when the initial energy $J\left( {{v_0}} \right)$ is negative.

\begin{theorem}\label{The.3-1}
Let $q > 2$ with $q - 1 > \max \left\{ {m,m\left( {p - 1} \right)} \right\}$. If $J\left( {{v_0}} \right) <0$, then the weak solution of problem \eqref{eq1.1} blows up in finite time ${T_{\max }}$. Furthermore, the upper bound for the blow-up time ${T_{\max }}$ is estimated by
\[{T_{\max }} \le \frac{{\left\| {v_0^{\frac{{1 + m}}{{2m}}}} \right\|_2^2}}{{\left( {2 - q} \right)J\left( {{v_0}} \right)}}.\]
 \end{theorem}
\begin{proof}
Set
\begin{align}\label{eq 3-1}
\gamma \left( t \right) =  - J\left( {v\left( t \right)} \right).
\end{align}
According to \eqref{eq 2-2} and \eqref{eq 3-1}, we have $\psi(0) = \frac{1}{1+m} \left\| v_0^{\frac{1+m}{2m}} \right\|_2^2 > 0$ and $\gamma(0) = -J(v_0) > 0$.
By \eqref{eq 2-8}, we obtain $$\gamma '\left( t \right) = \frac{{4m}}{{{{\left( {1 + m} \right)}^2}}}\left\| {{{\left( {{v^{\frac{{1 + m}}{{2m}}}}\left( t \right)} \right)}_t}} \right\|_2^2 \ge 0,$$
then $\gamma \left( t \right)$ is increasing on $\left[ {0,{T_{\max }}} \right)$, that is
\begin{align}\label{eq 3-2}
0 < \gamma(0) \le \gamma(t) \quad \text{for all } \quad t \in [0, T_{\max}).
\end{align}
Combining \eqref{eq 2-2}, \eqref{eq 2-5}, \eqref{eq 2-7}, $q>2$ and $q - 1 > \max \left\{ {m,m\left( {p - 1} \right)} \right\}$, we derive
\begin{align*}
\psi ^\prime \left( t \right) &= \frac{1}{m}\int_\Omega  {{v^{\frac{1}{m}}}\left( t \right){v_t}\left( t \right)dx}  =  - I\left( {v\left( t \right)} \right) \\
&= - \frac {{m + q - 1}}{m}J\left( {v\left( t \right)} \right) + \frac{{q - m - 1}}{{2m}}\left\| {\Delta v\left( t \right)} \right\|_2^2 + \frac{{m + q - 1 - pm}}{{pm}}\left\| {\nabla v\left( t \right)} \right\|_p^p \nonumber \\
& \ge  - \frac{{m + q - 1}}{{1 + m}}J\left( {v\left( t \right)} \right),
\end{align*}
which implies
\begin{align}\label{eq 3-3}
\psi '\left( t \right) \ge  - \frac{{m + q - 1}}{{1 + m}}J\left( {v\left( t \right)} \right) = \frac{{m + q - 1}}{{1 + m}}\gamma \left( t \right) > 0 \quad \text{for all} \quad t \in \left[ {0,{T_{\max }}} \right).
\end{align}
From \eqref{eq 3-3} and the Cauchy-Schwarz inequality, it holds
\begin{align}\label{eq 3-4}
\psi \left( t \right)\gamma '\left( t \right) &= \frac{1}{{1 + m}}\frac{{4m}}{{{{\left( {1 + m} \right)}^2}}}\left\| {{v^{\frac{{1 + m}}{{2m}}}}\left( t \right)} \right\|_2^2\left\| {{{\left( {{v^{\frac{{1 + m}}{{2m}}}}\left( t \right)} \right)}_t}} \right\|_2^2 \nonumber \\
&\ge \frac{1}{{1 + m}}\frac{{4m}}{{{{\left( {1 + m} \right)}^2}}}{\left( {\int_\Omega  {{v^{\frac{{1 + m}}{{2m}}}}\left( t \right){{\left( {{v^{\frac{{1 + m}}{{2m}}}}\left( t \right)} \right)}_t}dx} } \right)^2} \nonumber \\
&\ge \frac{{{m + q - 1}}}{{1 + m}}\psi '\left( t \right)\gamma \left( t \right).
\end{align}
Therefore, combining \eqref{eq 3-2} and \eqref{eq 3-4}, we obtain
\[{\left[ {{\psi ^{ - \frac{{{m + q - 1}}}{{1 + m}}}}\left( t \right)\gamma \left( t \right)} \right]^\prime } = {\psi ^{ - \frac{{{m + q - 1}}}{{1 + m}} - 1}}\left( t \right)\left[ {\psi \left( t \right)\gamma '\left( t \right) - \frac{{{m + q - 1}}}{{1 + m}}\psi '\left( t \right)\gamma \left( t \right)} \right] \ge 0,\]
which implies
\begin{align}\label{eq 3-5}
0 < {\psi ^{ - \frac{{{m + q - 1}}}{{1 + m}}}}\left( 0 \right)\gamma \left( 0 \right) \le {\psi ^{ - \frac{{{m + q - 1}}}{{1 + m}}}}\left( t \right)\gamma \left( t \right) \le \frac{1}{p}\psi '\left( t \right){\psi ^{ - \frac{{{m + q - 1}}}{{1 + m}}}}\left( t \right) = \frac{{1 + m}}{2-q}{\left( {{\psi ^{ - \frac{{{m + q - 1}}}{{1 + m}} + 1}}\left( t \right)} \right)^\prime }.
\end{align}
It follows from \eqref{eq 3-5} and $q > 2$ that
\[{\left( {{\psi ^{^{ - \frac{{{{m + q - 1}}}}{{1 + m}} + 1}}}\left( t \right)} \right)^\prime } \le \frac{q-2}{{1 + m}}{\psi ^{^{ - \frac{{{{m + q - 1}}}}{{1 + m}}}}}\left( 0 \right)\gamma \left( 0 \right),\]
then integrating it over $\left( {0,t} \right)$, we obtain
\begin{align}\label{eq 3-6}
\psi ^{\frac{{2-q}}{{1 + m}}}\left( t \right) \le  - \frac{q-2}{{1 + m}}{\psi ^{ - \frac{{{{m + q - 1}}}}{{1 + m}}}}\left( 0 \right)\gamma \left( 0 \right)t + {\psi ^{ - \frac{{{{m + q - 1}}}}{{1 + m}} + 1}}\left( 0 \right).
\end{align}
Note that the above inequality \eqref{eq 3-6} does not hold for all $t > 0$. Therefore ${T_{\max }} < +\infty$. Moreover,
taking $t \to {T_{\max }}$ in \eqref{eq 3-6}, we obtain
\[\mathop {\lim }\limits_{t \to T_{\max }^ - } {\psi ^{\frac{{2-q}}{{1 + m}}}}\left( t \right) = \frac{1}{{\mathop {\lim }\limits_{t \to T_{\max }^ - } {\psi ^{\frac{{q-2}}{{1 + m}}}}\left( t \right)}} = 0,\]
which implies $\mathop {\lim }\limits_{t \to T_{\max }^ - } \psi \left( t \right)=\mathop {\lim }\limits_{t \to T_{\max }^ - } \frac{1}{{1 + m}}\left\| {{v^{\frac{{1 + m}}{{2m}}}}\left( t \right)} \right\|_2^2 = \infty .$  Furthermore, by \eqref{eq 3-6} and \eqref{eq 3-1}, we derive
\[{T_{\max }} \le \frac{{\left\| {v_0^{\frac{{1 + m}}{{2m}}}} \right\|_2^2}}{{\left( {q - 2} \right)\gamma \left( 0 \right)}} = \frac{{\left\| {v_0^{\frac{{1 + m}}{{2m}}}} \right\|_2^2}}{{\left( {2 - q} \right)J\left( {{v_0}} \right)}}.\]
This the Theorem 3.1 is proved.

We next establish the finite-time blow-up of weak solutions when the initial energy $J\left( {{v_0}} \right)$ is positive.
\end{proof}
\begin{theorem}\label{The.3-2}
Assume that $q > 2$ with $q - 1 > \max \left\{ {m,m\left( {p - 1} \right)} \right\}$. If
\[0 < J\left( {{v_0}} \right) < \frac{1}{A}\left\| {v_0^{\frac{{1 + m}}{{2m}}}} \right\|_2^2\]
with the constant
\[A = \frac{{m + q - 1}}{{\frac{{\left( {q - m - 1} \right){B_2}}}{2} + \frac{{\left( {m + q - 1 - pm} \right){B_1}}}{p}}} > 0,\]
where ${B_1}$ and ${B_2}$ are defined as in \eqref{eq 2-1}, then the weak solution $v(t)$ of problem \eqref{eq1.1} blows up in finite time. Furthermore, the upper bound for the blow-up time ${T_{\max }}$ is estimated by
\[{T_{\max }} \le \frac{{2m\left( {2q + m - 3} \right)\left\| {v_0^{\frac{{1 + m}}{{2m}}}} \right\|_2^2}}{{{{\left( {q - 2} \right)}^2}\left( {m + q - 1} \right)\frac{1}{A}\left\| {v_0^{\frac{{1 + m}}{{2m}}}} \right\|_2^2 - J\left( {{v_0}} \right)}}.\]
 \end{theorem}
\begin{proof}
Suppose, for contradiction, that $v(t)$ is a global weak solution of problem \eqref{eq1.1}. Since
\[\int_0^t {{{\left\| {{{\left( {{v^{\frac{{1 + m}}{{2m}}}}\left( \tau  \right)} \right)}_\tau }} \right\|}_2}} d\tau  \ge {\left\| {\int_0^t {{{\left( {{v^{\frac{{1 + m}}{{2m}}}}\left( \tau  \right)} \right)}_\tau }} d\tau } \right\|_2} = {\left\| {{v^{\frac{{1 + m}}{{2m}}}}\left( t \right) - v_0^{\frac{{1 + m}}{{2m}}}} \right\|_2} \ge {\left\| {{v^{\frac{{1 + m}}{{2m}}}}\left( t \right)} \right\|_2} - {\left\| {v_0^{\frac{{1 + m}}{{2m}}}} \right\|_2}\]
for all $t \in \left[ {0, + \infty } \right)$, by the Cauchy-Schwarz inequality and \eqref{eq 2-8}, we obtain
\begin{align}\label{eq 3-7}
{\left\| {{v^{\frac{{1 + m}}{{2m}}}}\left( t \right)} \right\|_2} &\le {\left\| {v_0^{\frac{{1 + m}}{{2m}}}} \right\|_2} + {\int_0^t {\left\| {{{\left( {{v^{\frac{{1 + m}}{{2m}}}}\left( \tau  \right)} \right)}_\tau }} \right\|} _2}d\tau \nonumber \\
&\le {\left\| {v_0^{\frac{{1 + m}}{{2m}}}} \right\|_2} + {t^{\frac{1}{2}}}{\left( {\int_0^t {\left\| {{{\left( {{v^{\frac{{1 + m}}{{2m}}}}\left( \tau  \right)} \right)}_\tau }} \right\|_2^2} d\tau } \right)^{\frac{1}{2}}} \nonumber \\
&\le {\left\| {v_0^{\frac{{1 + m}}{{2m}}}} \right\|_2} + {t^{\frac{1}{2}}}{\left[ {\frac{{{{\left( {1 + m} \right)}^2}}}{{4m}}\left( {J\left( {{v_0}} \right) - J\left( {v\left( t \right)} \right)} \right)} \right]^{\frac{1}{2}}}.
\end{align}
Since $v\left( t \right)$ is a global weak solution of problem \eqref{eq1.1}, we obtain $J\left( {v\left( t \right)} \right) \ge 0$ for all $t \in \left[ {0, + \infty } \right)$. If it is false, there exists ${t_0} \in \left( {0, + \infty } \right)$ such that $J\left( {v\left( {{t_0}} \right)} \right) < 0$. 	Invoking the argument in the proof of Theorem 3.1, we get $v(t)$ blows up in finite time, which is a contradiction. Hence, \eqref{eq 3-7} yields
\begin{align}\label{eq 3-8}
{\left\| {{v^{\frac{{1 + m}}{{2m}}}}\left( t \right)} \right\|_2} \le {\left\| {v_0^{\frac{{1 + m}}{{2m}}}} \right\|_2} + \frac{{1 + m}}{{2\sqrt m }}{t^{\frac{1}{2}}}{\left( {J\left( {{v_0}} \right)} \right)^{^{_2^1}}} \quad \text{for all} \quad t \in \left[ {0, + \infty } \right).
\end{align}
On the other hand, from $q - 1 > \max \left\{ {m,m\left( {p - 1} \right)} \right\}$, \eqref{eq 2-1}, \eqref{eq 2-7} and \eqref{eq 2-8}, we get
\begin{align}\label{eq 3-9}
\psi '\left( t \right) &=  - \frac {{m + q - 1}}{m}J\left( {v\left( t \right)} \right) + \frac{{q - m - 1}}{{2m}}\left\| {\Delta v\left( t \right)} \right\|_2^2 + \frac{{m + q - 1 - pm}}{{pm}}\left\| {\nabla v\left( t \right)} \right\|_p^p \nonumber \\
&\ge  - \frac{{m + q - 1}}{m}J\left( {v\left( t \right)} \right) + \frac{{\left( {q - m - 1} \right){B_2}}}{{2m}}\left\| {{v^{\frac{{1 + m}}{{2m}}}}\left( t \right)} \right\|_2^2 + \frac{{\left( {m + q - 1 - pm} \right){B_1}}}{{pm}}\left\| {{v^{\frac{{1 + m}}{{2m}}}}\left( t \right)} \right\|_2^2 \nonumber \\
&= \frac{{\left( {1 + m} \right)\left( {m + q - 1} \right)}}{{Am}}\left( {\psi \left( t \right) - \frac{A}{{1 + m}}J\left( {v\left( t \right)} \right)} \right).
\end{align}
Since
\[\frac{d}{{dt}}J\left( {v\left( t \right)} \right) =  - \frac{{4m}}{{{{\left( {1 + m} \right)}^2}}}\left\| {{{\left( {{v^{\frac{{1 + m}}{{2m}}}}\left( t \right)} \right)}_t}} \right\|_2^2 \le 0,\]
it follows from \eqref{eq 3-9} that
\[\frac{d}{{dt}}\left( {\psi \left( t \right) - \frac{A}{{1 + m}}J\left( {v\left( t \right)} \right)} \right) \ge \frac{d}{{dt}}\psi \left( t \right) \ge \frac{{\left( {1 + m} \right)\left( {m + q - 1} \right)}}{{Am}}\left( {\psi \left( t \right) - \frac{A}{{1 + m}}J\left( {v\left( t \right)} \right)} \right),\]
which implies
\begin{align}\label{eq 3-10}
\frac{d}{{dt}}H\left( t \right) \ge \frac{{\left( {1 + m} \right)\left( {m + q - 1} \right)}}{{Am}}H\left( t \right) \quad \text{for all } \quad t \in \left[ {0, + \infty } \right),
\end{align}
where $H\left( t \right): = \psi \left( t \right) - \frac{A}{{1 + m}}J\left( {v\left( t \right)} \right)$. From \eqref{eq 3-10} and the Gronwall inequality, it follows that
\[H\left( t \right) \ge {e^{\frac{{\left( {1 + m} \right)\left( {m + q - 1} \right)}}{{Am}}t}}H\left( 0 \right),\]
therefore
\[\frac{1}{{1 + m}}\left\| {{v^{\frac{{1 + m}}{{2m}}}}\left( t \right)} \right\|_2^2 \ge \frac{A}{{1 + m}}J\left( {v\left( t \right)} \right) + {e^{\frac{{\left( {1 + m} \right)\left( {m + q - 1} \right)}}{{Am}}t}}H\left( 0 \right)\] for all $t \in \left[ {0, + \infty } \right)$.
It follows from \(0 < J\left( {{v_0}} \right) < \frac{1}{A}\left\| {v_0^{\frac{{1 + m}}{{2m}}}} \right\|_2^2\) that \(H\left( 0 \right) > 0\). On the other hand, from \(0 \le J\left( {v\left( t \right)} \right) \le J\left( {{v_0}} \right)\) for all \(t \in \left[ {0, + \infty } \right)\), we have
\[\frac{1}{{1 + m}}\left\| {{v^{\frac{{1 + m}}{{2m}}}}\left( t \right)} \right\|_2^2 \ge {e^{\frac{{\left( {1 + m} \right)\left( {m + q - 1} \right)}}{{Am}}t}}H\left( 0 \right).\]
This leads to a contradiction with \eqref{eq 3-8} for \(t\) sufficiently large. Consequently, we conclude that \({T_{\max }} < +\infty \).

Next, we will obtain the upper bound for the blow-up time \({T_{\max }}\). Based on \eqref{eq 2-1}, \eqref{eq 2-7} and \eqref{eq 2-8}, we have
\begin{align*}
I\left( {{v_0}} \right) &= \frac{{m + q - 1}}{m}J\left( {{v_0}} \right) - \frac{{q - m - 1}}{{2m}}\left\| {\Delta {v_0}} \right\|_2^2 - \frac{{m + q - 1 - pm}}{{pm}}\left\| {\nabla {v_0}} \right\|_p^p \nonumber \\
&\le \frac{{m + q - 1}}{m}J\left( {{v_0}} \right) - \left( {\frac{{\left( {q - m - 1} \right){B_2}}}{{2m}} + \frac{{\left( {m + q - 1 - pm} \right){B_1}}}{{pm}}} \right)\left\| {v_0^{\frac{{1 + m}}{{2m}}}} \right\|_2^2 \nonumber \\
&= \frac{{m + q - 1}}{m}\left( {J\left( {{v_0}} \right) - \frac{1}{A}\left\| {v_0^{\frac{{1 + m}}{{2m}}}} \right\|_2^2} \right) \nonumber \\
&< 0.
\end{align*}
We assert that \(I\left( {v\left( t \right)} \right) < 0\) for all \(t \in \left[ {0,{T_{\max }}} \right)\). Otherwise, there exists a \(\bar t \in \left( {0,{T_{\max }}} \right)\) such that \(I\left( {v\left( {\bar t} \right)} \right) = 0\) and \(I\left( {v\left( t \right)} \right) < 0\) for all \(t \in \left[ {0,\bar t} \right)\). Combining with \eqref{eq 2-2}, we have \(\psi '(t) =  - I\left( {v\left( t \right)} \right) > 0\) for all \(t \in \left[ {0,\bar t} \right)\), which means that \(\psi (t)\) is strictly increasing on \(\left[ {0,\bar t} \right)\). Consequently,
\begin{align}\label{eq 3-11}
0 < J\left( {{v_0}} \right) < \frac{1}{A}\left\| {v_0^{\frac{{1 + m}}{{2m}}}} \right\|_2^2 < \frac{1}{A}\left\| {{v^{\frac{{1 + m}}{{2m}}}}\left( {\bar t} \right)} \right\|_2^2.
\end{align}
In addition, by \eqref{eq 2-1}, \eqref{eq 2-7} and \(I\left( {v\left( {\bar t} \right)} \right) = 0\), we have
\begin{align*}
J\left( {{v_0}} \right) &> \frac{m}{{m + q - 1}}I\left( {v\left( {\bar t} \right)} \right) + \frac{{q - m - 1}}{{2\left( {m + q - 1} \right)}}\left\| {\Delta v\left( {\bar t} \right)} \right\|_2^2 + \frac{{m + q - 1 - pm}}{{p\left( {m + q - 1} \right)}}\left\| {\nabla v\left( {\bar t} \right)} \right\|_p^p \nonumber \\
&\ge \left( {\frac{{\left( {q - m - 1} \right){B_2}}}{{2\left( {m + q - 1} \right)}} + \frac{{\left( {m + q - 1 - pm} \right){B_1}}}{{p\left( {m + q - 1} \right)}}} \right)\left\| {{v^{\frac{{1 + m}}{{2m}}}}\left( {\bar t} \right)} \right\|_2^2 \nonumber \\
&= \frac{1}{A}\left\| {{v^{\frac{{1 + m}}{{2m}}}}\left( {\bar t} \right)} \right\|_2^2,
\end{align*}
which contradicts with \eqref{eq 3-11}. Hence, \(I\left( {v\left( t \right)} \right) < 0\) for all \(t \in \left[ {0,{T_{\max }}} \right)\) and \(\psi (t)\) is strictly increasing on \(\left[ {0,{T_{\max }}} \right)\). Since \(0 < J\left( {{v_0}} \right) < \frac{1}{A}\left\| {v_0^{\frac{{1 + m}}{{2m}}}} \right\|_2^2\), we have
\[H\left( 0 \right) = \psi \left( 0 \right) - \frac{A}{{1 + m}}J\left( {{v_0}} \right) = \frac{1}{{1 + m}}\left\| {v_0^{\frac{{1 + m}}{{2m}}}} \right\|_2^2 - \frac{A}{{1 + m}}J\left( {{v_0}} \right) > 0.\]

For any \(T \in \left( {0,{T_{\max }}} \right)\), \(\beta  > 0\) and \(\sigma  > 0\), we define an auxiliary function
\begin{align}\label{eq 3-12}
F(t): = \frac{1}{{1 + m}}\int_0^t {\left\| {{v^{\frac{{1 + m}}{{2m}}}}\left( \tau  \right)} \right\|} _2^2d\tau  + \frac{{T - t}}{{1 + m}}\left\| {v_0^{\frac{{1 + m}}{{2m}}}} \right\|_2^2 + \frac{{m\beta }}{{1 + m}}{\left( {t + \sigma } \right)^2}, \quad  \quad t \in \left[ {0,T} \right].
\end{align}
By \eqref{eq 2-7}, \eqref{eq 2-8} and \eqref{eq 3-12}, we have
\begin{align}\label{eq 3-13}
F'\left( t \right) &= \frac{1}{{1 + m}}\left\| {{v^{\frac{{1 + m}}{{2m}}}}\left( t \right)} \right\|_2^2 - \frac{1}{{1 + m}}\left\| {v_0^{\frac{{1 + m}}{{2m}}}} \right\|_2^2 + \frac{{2m\beta }}{{1 + m}}(t + \sigma ) \nonumber \\
&= \frac{1}{{1 + m}}\int_0^t {\frac{d}{{d\tau }}\left\| {{v^{\frac{{1 + m}}{{2m}}}}\left( \tau  \right)} \right\|_2^2} d\tau  + \frac{{2m\beta }}{{1 + m}}(t + \sigma ) \nonumber \\
&= \frac{1}{m}\int_0^t {\int_\Omega  {{\mkern 1mu} {v^{\frac{1}{m}}}\left( \tau  \right){v_\tau }\left( \tau  \right)dxd\tau } }  + \frac{{2m\beta }}{{1 + m}}(t + \sigma )
\end{align}
and
\begin{align}\label{eq 3-14}
F''\left( t \right) &= \frac{1}{m}\int_\Omega  {{v^{\frac{1}{m}}}\left( t \right){v_t}\left( t \right)} {\mkern 1mu} dx + \frac{{2m\beta }}{{1 + m}} \nonumber \\
&=  - \frac{{m + q - 1}}{m}J\left( {v\left( t \right)} \right) + \frac{{q - m - 1}}{{2m}}\left\| {\Delta v\left( t \right)} \right\|_2^2 + \frac{{m + q - 1 - pm}}{{pm}}\left\| {\nabla v\left( t \right)} \right\|_p^p + \frac{{2m\beta }}{{1 + m}} \nonumber \\
&=  - \frac{{m + q - 1}}{m}J\left( {{v_0}} \right) + \frac{{4\left( {m + q - 1} \right)}}{{{{\left( {1 + m} \right)}^2}}}\int_0^t {\left\| {{{\left( {{v^{\frac{{1 + m}}{{2m}}}}\left( \tau  \right)} \right)}_\tau }} \right\|} _2^2d\tau  + \frac{{q - m - 1}}{{2m}}\left\| {\Delta v\left( t \right)} \right\|_2^2 \nonumber \\
&\quad+\frac{{m + q - 1 - pm}}{{pm}}\left\| {\nabla v\left( t \right)} \right\|_p^p + \frac{{2m\beta }}{{1 + m}}.
\end{align}
By using the Cauchy-Schwarz inequality and the Young inequality, we obtain
\begin{align}\label{eq 3-15}
\xi \left( t \right): = &\left( {\frac{1}{m}\int_0^t {\left\| {{v^{\frac{{1 + m}}{{2m}}}}\left( \tau  \right)} \right\|_2^2} {\mkern 1mu} d\tau  + \beta {{\left( {t + \sigma } \right)}^2}} \right)\left( {\frac{{4m}}{{{{\left( {1 + m} \right)}^2}}}\int_0^t {\left\| {{{\left( {{v^{\frac{{1 + m}}{{2m}}}}\left( \tau  \right)} \right)}_\tau }} \right\|_2^2} {\mkern 1mu} d\tau  + \frac{{4{m^2}\beta }}{{{{\left( {1 + m} \right)}^2}}}} \right) \nonumber \\
&- {\left( {\frac{1}{m}\int_0^t {\int_\Omega  {{v^{\frac{1}{m}}}\left( \tau  \right){v_\tau }\left( \tau  \right)} } {\mkern 1mu} dxd\tau  + \frac{{2m\beta }}{{1 + m}}\left( {t + \sigma } \right)} \right)^2} \ge 0.
\end{align}
for all \(t \in \left[ {0,T} \right]\). Therefore, in view of (\ref{eq 3-13})--(\ref{eq 3-15}), for any \(\lambda  > 1\), we get
\begin{align}\label{eq 3-16}
& \quad F(t)F''(t) - \lambda {\left( {F'(t)} \right)^2}\nonumber \\
&\ge F(t)\left( {F''(t) - \frac{{4\lambda }}{{1 + m}}\int_0^t {\left\| {{{\left( {{v^{\frac{{1 + m}}{{2m}}}}\left( \tau  \right)} \right)}_\tau }} \right\|_2^2} {\mkern 1mu} d\tau  - \frac{{4m\beta \lambda }}{{1 + m}}} \right)\nonumber \\
&= F(t)\left[ { - \frac{{m + q - 1}}{m}J\left( {{v_0}} \right) + \left( {\frac{{4\left( {m + q - 1} \right)}}{{{{\left( {1 + m} \right)}^2}}} - \frac{{4\lambda }}{{1 + m}}} \right)\int_0^t {\left\| {{{\left( {{v^{\frac{{1 + m}}{{2m}}}}\left( \tau  \right)} \right)}_\tau }} \right\|} _2^2d\tau } \right]\nonumber \\
&\quad+ F(t)\left[ {\frac{{q - m - 1}}{{2m}}\left\| {\Delta v\left( t \right)} \right\|_2^2 + \frac{{m + q - 1 - pm}}{{pm}}\left\| {\nabla v\left( t \right)} \right\|_p^p + \left( {\frac{{2m - 4m\lambda }}{{1 + m}}} \right)\beta } \right]\nonumber \\
& \ge F(t)\left[ { - \frac{{m + q - 1}}{m}J\left( {{v_0}} \right) + \left( {\frac{{4\left( {m + q - 1} \right)}}{{{{\left( {1 + m} \right)}^2}}} - \frac{{4\lambda }}{{1 + m}}} \right)\int_0^t {\left\| {{{\left( {{v^{\frac{{1 + m}}{{2m}}}}\left( \tau  \right)} \right)}_\tau }} \right\|} _2^2d\tau } \right] \nonumber \\
&\quad+ F(t)\left[ {\frac{{\left( {q - m - 1} \right){B_2}}}{{2m}}\left\| {{v^{\frac{{1 + m}}{{2m}}}}\left( t \right)} \right\|_2^2 + \frac{{\left( {m + q - 1 - pm} \right){B_1}}}{{pm}}\left\| {{v^{\frac{{1 + m}}{{2m}}}}\left( t \right)} \right\|_2^2 + \left( {\frac{{2m - 4m\lambda }}{{1 + m}}} \right)\beta } \right] \nonumber \\
&= F(t)\left[ { - \frac{{m + q - 1}}{m}J\left( {{v_0}} \right) + \left( {\frac{{4\left( {m + q - 1} \right)}}{{{{\left( {1 + m} \right)}^2}}} - \frac{{4\lambda }}{{1 + m}}} \right)\int_0^t {\left\| {{{\left( {{v^{\frac{{1 + m}}{{2m}}}}\left( \tau  \right)} \right)}_\tau }} \right\|} _2^2d\tau } \right] \nonumber \\
&\quad+ F(t)\left[ {\frac{{m + q - 1}}{m}\frac{1}{A}\left\| {{v^{\frac{{1 + m}}{{2m}}}}\left( t \right)} \right\|_2^2 + \left( {\frac{{2m - 4m\lambda }}{{1 + m}}} \right)\beta } \right]
\end{align}
for any \(t \in \left[ {0,T} \right]\). Taking \(\lambda  = \frac{{m + q - 1}}{{1 + m}} = 1 + \frac{{q - 2}}{{1 + m}} > 1\) in \eqref{eq 3-16}, we deduce that
\begin{align}\label{eq 3-17}
F(t)F''(t) - \frac{{m + q - 1}}{{1 + m}}{\left( {F'(t)} \right)^2} &\ge F(t)\left( {\frac{{m + q - 1}}{m}\left( {\frac{1}{A}\left\| {{v^{\frac{{1 + m}}{{2m}}}}\left( t \right)} \right\|_2^2 - J\left( {{v_0}} \right)} \right) - \frac{{2m\beta \left( {2q + m - 3} \right)}}{{{{\left( {1 + m} \right)}^2}}}} \right) \nonumber \\
&\ge 0,
\end{align}
where \(\beta  \in \left( {0,\frac{{\left( {m + q - 1} \right){{\left( {1 + m} \right)}^3}H\left( 0 \right)}}{{2A{m^2}\left( {2q + m - 3} \right)}}} \right]\). Setting \(G\left( t \right) = {F^{1 - \frac{{m + q - 1}}{{1 + m}}}}\left( t \right)\) for \(t \in \left[ {0,T} \right]\). By a straightforward computation, it holds that
\begin{align*}
G'\left( t \right) = \left( {1 - \frac{{m + q - 1}}{{1 + m}}} \right){F^{ - \frac{{m + q - 1}}{{1 + m}}}}\left( t \right)F'\left( t \right),
\end{align*}
\begin{align}\label{eq 3-18}
G''\left( t \right) = \left( {1 - \frac{{m + q - 1}}{{1 + m}}} \right){F^{ - \frac{{m + q - 1}}{{1 + m}} - 1}}\left( t \right)\left[ {F\left( t \right)F''\left( t \right) - \frac{{m + q - 1}}{{1 + m}}{{\left( {F'\left( t \right)} \right)}^2}} \right].
\end{align}
Therefore, by \eqref{eq 3-17}, \eqref{eq 3-18} and \(\frac{{m + q - 1}}{{1 + m}} > 1\), we have \(G''\left( t \right) \le 0\) for all \(t \in \left[ {0,T} \right]\). Thus the function \(G\left( t \right)\) is concave on \(\left[ {0,T} \right]\), which implies \(G'\left( T \right) \le G'\left( 0 \right).\) Integrating both sides over \(\left[ {0,T} \right]\), we obtain
\begin{align}\label{eq 3-19}
G\left( T \right) \le G\left( 0 \right) + G'\left( 0 \right)T.
\end{align}
Since \(F(0) = T\psi \left( 0 \right) + \frac{{m\beta }}{{1 + m}}{\sigma ^2} > 0\) and \(F(t)\) is an increasing function on \(\left[ {0,T} \right]\), it follows that
\begin{align}\label{eq 3-20}
G\left( 0 \right) = {F^{1 - \frac{{m + q - 1}}{{1 + m}}}}\left( 0 \right) > 0 \quad and \quad G\left( T \right) = {F^{1 - \frac{{m + q - 1}}{{1 + m}}}}\left( T \right) > 0
\end{align}
for any \(T \in \left( {0,{T_{\max }}} \right)\). In addition, from \eqref{eq 3-20}, \(F\left( 0 \right) > 0,F'\left( 0 \right) > 0\) and \(\frac{{m + q - 1}}{{1 + m}} > 1\), we deduce
\begin{align}\label{eq 3-21}
G'\left( 0 \right) = \left( {1 - \frac{{m + q - 1}}{{1 + m}}} \right){F^{ - \frac{{m + q - 1}}{{1 + m}}}}\left( 0 \right)F'\left( 0 \right) = \left( {1 - \frac{{m + q - 1}}{{1 + m}}} \right)G\left( 0 \right)\frac{{F'\left( 0 \right)}}{{F\left( 0 \right)}} < 0.
\end{align}
Then, from (\ref{eq 3-19})--(\ref{eq 3-21}), it follows that
\begin{align}\label{eq 3-22}
T \le  - \frac{{G\left( 0 \right)}}{{G'\left( 0 \right)}} = \frac{{\left( {1 + m} \right)F\left( 0 \right)}}{{\left( {q - 2} \right)F'\left( 0 \right)}} = \frac{{\left( {1 + m} \right)\left\| {v_0^{\frac{{1 + m}}{{2m}}}} \right\|_2^2}}{{2m\beta \sigma \left( {q - 2} \right)}}T + \frac{{\left( {1 + m} \right)\sigma }}{{2\left( {q - 2} \right)}}
\end{align}
for any \(T \in \left( {0,{T_{\max }}} \right)\), \(\beta  \in \left( {0,\frac{{\left( {m + q - 1} \right){{\left( {1 + m} \right)}^3}H\left( 0 \right)}}{{2A{m^2}\left( {2q + m - 3} \right)}}} \right]\) and \(\sigma  > 0\). Now, we fix
\[{\beta _0} \in \left( {0,\frac{{\left( {m + q - 1} \right){{\left( {1 + m} \right)}^3}H\left( 0 \right)}}{{2A{m^2}\left( {2q + m - 3} \right)}}} \right]\]
with the aim of achieving \(0 < \frac{{\left( {1 + m} \right)\left\| {v_0^{\frac{{1 + m}}{{2m}}}} \right\|_2^2}}{{2m{\beta _0}\sigma \left( {q - 2} \right)}} < 1\) for any \(\sigma  \in \left( {\frac{{\left( {1 + m} \right)\left\| {v_0^{\frac{{1 + m}}{{2m}}}} \right\|_2^2}}{{2m{\beta _0}\left( {q - 2} \right)}}, + \infty } \right)\).
Then from \eqref{eq 3-22}, we have
\begin{align}\label{eq 3-23}
{T_{\max }} \le \frac{{m\left( {1 + m} \right){\beta _0}{\sigma ^2}}}{{2\left( {q - 2} \right)m{\beta _0}\sigma  - \left( {1 + m} \right)\left\| {v_0^{\frac{{1 + m}}{{2m}}}} \right\|_2^2}}
\end{align}
for any \(\sigma  \in \left( {\frac{{\left( {1 + m} \right)\left\| {v_0^{\frac{{1 + m}}{{2m}}}} \right\|_2^2}}{{2m{\beta _0} \left( {q - 2} \right)}}, + \infty } \right)\). We define a function \({T_{{\beta _0}}}\left( \sigma  \right)\) as follows
\begin{align*}
{T_{{\beta _0}}}\left( \sigma  \right): = \frac{{m\left( {1 + m} \right){\beta _0}{\sigma ^2}}}{{2\left( {q - 2} \right)m{\beta _0}\sigma  - \left( {1 + m} \right)\left\| {v_0^{\frac{{1 + m}}{{2m}}}} \right\|_2^2}},\quad \sigma  \in \left( {\frac{{\left( {1 + m} \right)\left\| {v_0^{\frac{{1 + m}}{{2m}}}} \right\|_2^2}}{{2m{\beta _0}\left( {q - 2} \right)}}, + \infty } \right).
\end{align*}
By the method of finding the minimum of a function, we conclude that \({T_{{\beta _0}}}\left( \sigma  \right)\) attains a unique minimum at
\[{\sigma _{{\beta _0}}}: = \frac{{\left( {1 + m} \right)\left\| {v_0^{\frac{{1 + m}}{{2m}}}} \right\|_2^2}}{{\left( {q - 2} \right)m{\beta _0}}}.\]
Consequently, from \eqref{eq 3-23}, it follows that
\[{T_{\max }} \le \mathop {\inf }\limits_{\sigma  \in \left( {\frac{{\left( {1 + m} \right)\left\| {v_0^{\frac{{1 + m}}{{2m}}}} \right\|_2^2}}{{2m{\beta _0}\left( {q - 2} \right)}}, + \infty } \right)} {T_{{\beta _0}}}\left( \sigma  \right) = {T_{{\beta _0}}}\left( {{\sigma _{{\beta _0}}}} \right) = \frac{{{{\left( {1 + m} \right)}^2}\left\| {v_0^{\frac{{1 + m}}{{2m}}}} \right\|_2^2}}{{m{\beta _0}{{\left( {q - 2} \right)}^2}}}\]
for any \({\beta _0} \in \left( {0,\frac{{\left( {m + q - 1} \right){{\left( {1 + m} \right)}^3}H\left( 0 \right)}}{{2A{m^2}\left( {2q + m - 3} \right)}}} \right]\). Finally, by combining the above results and the range of values for \({\beta _0}\), it holds that
\begin{align*}
{T_{\max }} &\le \mathop {\inf }\limits_{{\beta _0} \in \left( {0,\frac{{\left( {m + q - 1} \right){{\left( {1 + m} \right)}^3}H\left( 0 \right)}}{{2A{m^2}\left( {2q + m - 3} \right)}}} \right]} \frac{{{{\left( {1 + m} \right)}^2}\left\| {v_0^{\frac{{1 + m}}{{2m}}}} \right\|_2^2}}{{m{\beta _0}{{\left( {q - 2} \right)}^2}}} \nonumber \\
&= \frac{{2m\left( {2q + m - 3} \right)\left\| {v_0^{\frac{{1 + m}}{{2m}}}} \right\|_2^2}}{{{{\left( {q - 2} \right)}^2}\left( {m + q - 1} \right)\frac{1}{A}\left\| {v_0^{\frac{{1 + m}}{{2m}}}} \right\|_2^2 - J\left( {{v_0}} \right)}}.
\end{align*}
This completes the proof of Theorem \ref{The.3-2}.
\end{proof}
%%% ---------------------------------------------------%%% ---------------------------------------------------
\section{Extinction and non-extinction of solutions in finite time}

In this section, by employing energy estimates and specific ordinary differential
inequalities, we characterize extinction and non-extinction phenomena of solutions
within finite time. Moreover, under appropriate conditions, we establish threshold results
for extinction and non-extinction phenomena.
\begin{theorem}\label{The.4-1}
Assume that \(1 - m < q < 2\). If \({\left\| {v_0^{\frac{{m + 1}}{{2m}}}} \right\|_2}{\rm{ > }}{\left( {D_1^{ - 1}{D_2}} \right)^{\frac{{1 + m}}{{2\left( {2 - q} \right)}}}}\), then the weak solution \(v\left( t \right)\) of problem \eqref{eq1.1} vanishes in finite time. Furthermore, the upper bound of extinction rate for \(v\left( t \right)\) is given by
\[\left\{ \begin{array}{l}
{\left\| {{v^{\frac{{1 + m}}{{2m}}}}\left( t \right)} \right\|_2} \le {\left[ {\left\| {v_0^{\frac{{1 + m}}{{2m}}}} \right\|_2^{\frac{{2\left( {2 - q} \right)}}{{1 + m}}} + \frac{{2 - q}}{2}\left( {{D_2} - {D_1}\left\| {v_0^{\frac{{1 + m}}{{2m}}}} \right\|_2^{\frac{{2\left( {2 - q} \right)}}{{1 + m}}}} \right)t} \right]^{\frac{{1 + m}}{{2\left( {2 - q} \right)}}}},\quad \quad 0 < t < {T_{\max }},\\
{\left\| {{v^{\frac{{1 + m}}{{2m}}}}\left( t \right)} \right\|_2} = 0,\quad \quad \quad \quad \quad \quad \quad \quad \quad \quad \quad \quad \quad \quad \quad \quad \quad \quad \quad \quad \quad {\rm{                                                                        }}t \ge {T_{\max }},
\end{array} \right.\]
where
\[{T_{\max }} = \frac{{\left\| {v_0^{\frac{{1 + m}}{{2m}}}} \right\|_2^{\frac{{2\left( {2 - q} \right)}}{{1 + m}}}}}{{\frac{{2 - q}}{2}\left( {{D_1}\left\| {v_0^{\frac{{1 + m}}{{2m}}}} \right\|_2^{\frac{{2\left( {2 - q} \right)}}{{1 + m}}} - {D_2}} \right)}},\]\\
\({D_1} = {B_1} + {B_2}\) and \({D_2} = {\left| \Omega  \right|^{\frac{{2 - q}}{{1 + m}}}}\).
 \end{theorem}
\begin{proof}
Multiplying \eqref{eq1.1} by \(v\left( t \right)\) and integrating over \(\Omega \), then combining with the definition of \(\phi \left( t \right)\) as in \eqref{eq 2-3}, we obtain
\begin{align}\label{eq 4-1}
\phi '\left( t \right) + \left( {1 + m} \right)\left\| {\Delta v\left( t \right)} \right\|_2^2 + \left( {1 + m} \right)\left\| {\nabla v\left( t \right)} \right\|_p^p = \left( {1 + m} \right)\left\| {v\left( t \right)} \right\|_{\frac{{m + q - 1}}{m}}^{\frac{{m + q - 1}}{m}}.
\end{align}
By \eqref{eq 2-1}, there exist two constants \({B_1}\) and \({B_2}\) such that
\begin{align*}
\left\| {{v^{\frac{{1 + m}}{{2m}}}}\left( t \right)} \right\|_2^2 \le B_1^{ - 1}\left\| {\nabla v\left( t \right)} \right\|_p^p \quad and \quad \left\| {{v^{\frac{{1 + m}}{{2m}}}}\left( t \right)} \right\|_2^2 \le B_2^{ - 1}\left\| {\Delta v\left( t \right)} \right\|_2^2,
\end{align*}
respectively. Therefore, \eqref{eq 4-1} can be rewritten as
\begin{align}\label{eq 4-2}
\phi '\left( t \right) + \left( {1 + m} \right){D_1}\phi \left( t \right) \le \left( {1 + m} \right)\left\| {v\left( t \right)} \right\|_{\frac{{m + q - 1}}{m}}^{\frac{{m + q - 1}}{m}}.
\end{align}
According to the H\"{o}lder inequality, we have
\begin{align}\label{eq 4-3}
\left\| {v\left( t \right)} \right\|_{\frac{{m + q - 1}}{m}}^{\frac{{m + q - 1}}{m}} \le {\left| \Omega  \right|^{^{\frac{{2 - q}}{{1 + m}}}}}{\left( {{{\int\limits_\Omega  v }^{\frac{{1 + m}}{m}}}\left( t \right)dx} \right)^{\frac{{m + q - 1}}{{1 + m}}}} = {D_2}{\phi ^{^{\frac{{m + q - 1}}{{1 + m}}}}}\left( t \right).
\end{align}
Combining \eqref{eq 4-2} with \eqref{eq 4-3} yields
\begin{align}\label{eq 4-4}
\phi '\left( t \right) \le \left( {1 + m} \right){D_2}{\phi ^{\frac{{m + q - 1}}{{1 + m}}}}\left( t \right) - \left( {1 + m} \right){D_1}\phi \left( t \right).
\end{align}
Set \({\rm Z}\left( t \right) = {\phi ^{\frac{{2 - q}}{{1 + m}}}}\left( t \right).\) It follows from \eqref{eq 4-4} that
\begin{align}\label{eq 4-5}
Z'\left( t \right) = \frac{{2 - q}}{{1 + m}}{\phi ^{^{\frac{{2 - q}}{{1 + m}} - 1}}}\left( t \right)\phi '\left( t \right) \le \left( {2 - q} \right)\left[ {{D_2} - {D_1}Z\left( t \right)} \right]: = \chi \left( t \right).
\end{align}
From \eqref{eq 4-5} and \({\left\| {v_0^{\frac{{m + 1}}{{2m}}}} \right\|_2}{\rm{ > }}{\left( {D_1^{ - 1}{D_2}} \right)^{\frac{{1 + m}}{{2\left( {2 - q} \right)}}}}\), we derive \(\chi \left( 0 \right) < 0\). By the continuity of \(\chi \left( t \right)\), there exists a sufficiently small \({T_0} > 0\) such that \(\chi \left( t \right) < \frac{{\chi \left( 0 \right)}}{2} < 0\) for all \(0 < t \le {T_0}\). Hence \(Z'\left( t \right) \le \frac{{\chi \left( 0 \right)}}{2}\), and integrating it over \(\left( {0,t} \right)\), we obtain
\begin{align}\label{eq 4-6}
\left\{ \begin{array}{l}
Z\left( t \right) \le Z\left( 0 \right) + \frac{{\chi \left( 0 \right)}}{2}t,\quad \quad \quad \quad \quad {\rm{               0 <  }}t < {T_{\max }},\\
Z\left( t \right) = 0,\quad \quad \quad \quad \quad \quad \quad \quad \quad \quad {\rm{                                                                        }}t \ge {T_{\max }}.
\end{array} \right.
\end{align}
Hence the conclusion of Theorem 4.1 follows by \eqref{eq 4-6}.
\end{proof}

\begin{theorem}\label{The.4-2}
Assume that \(1 - m < q < 2 < p\) and \(q - 1 < m\left( {p - 1} \right)\). If \(J\left( {{v_0}} \right) \le 0\) and \({\left\| {v_0^{\frac{{m + 1}}{{2m}}}} \right\|_2} < {\left( {{D_4}D_3^{ - 1}} \right)^{\frac{{1 + m}}{{2\left( {2 - q} \right)}}}}\), then the weak solution \(v\left( t \right)\) of problem \eqref{eq1.1} vanishes in finite time. Furthermore, the lower bound of extinction rate for \(v\left( t \right)\) is given by
\[\left\{ \begin{array}{l}
{\left\| {{v^{\frac{{1 + m}}{{2m}}}}\left( t \right)} \right\|_2} \ge {\left[ {{D_4}D_3^{ - 1} + \left( {\left\| {v_0^{\frac{{1 + m}}{{2m}}}} \right\|_2^{\frac{{2\left( {2 - q} \right)}}{{1 + m}}} - {D_4}D_3^{ - 1}} \right){e^{{D_3}t}}} \right]^{\frac{{2\left( {2 - q} \right)}}{{1 + m}}}},\quad \quad{\rm{    }}0 < t < {T_{\max }},\\
{\left\| {{v^{\frac{{1 + m}}{{2m}}}}\left( t \right)} \right\|_2} = 0,\quad \quad \quad \quad \quad \quad \quad \quad \quad \quad \quad \quad \quad \quad \quad \quad \quad \quad \quad{\rm{                                                                     }}t \ge {T_{\max }},
\end{array} \right.\]
where
\[{T_{\max }} = \frac{1}{{{D_3}}}\log \frac{{{D_4}D_3^{ - 1}}}{{{D_4}D_3^{ - 1} - \left\| {v_0^{\frac{{1 + m}}{{2m}}}} \right\|_2^{\frac{{2\left( {2 - q} \right)}}{{1 + m}}}}},\]\\
\({D_3} = \frac{{\left( {2 - q} \right)\left( {p - 2} \right)}}{2}B_2\) and \({D_4} = \frac{{\left[ {m(p - 1) - (q - 1)} \right]\left( {2 - q} \right)}}{{m + q - 1}}{\left| \Omega  \right|^{\frac{{2 - q}}{{1 + m}}}}\).
 \end{theorem}
\begin{proof}
We derive from \eqref{eq 2-1},\eqref{eq 2-3},(\ref{eq 2-5})--(\ref{eq 2-8}), \(J\left( {{v_0}} \right) \le 0\) and the H\"{o}lder inequality that
\begin{align}\label{eq 4-7}
\phi '\left( t \right) &= \int_\Omega  {\frac{{1 + m}}{m}{v^{\frac{1}{m}}}\left( t \right){v_t}\left( t \right)dx}\nonumber \\
&=  - \left( {1 + m} \right)I\left( {v\left( t \right)} \right)\nonumber \\
&= \left( {1 + m} \right)\left( { - pJ\left( {v\left( t \right)} \right) + \frac{{p - 2}}{2}\left\| {\Delta v\left( t \right)} \right\|_2^2 - \frac{{m(p - 1) - (q - 1)}}{{m + q - 1}}\left\| {v\left( t \right)} \right\|_{\frac{{m + q - 1}}{m}}^{\frac{{m + q - 1}}{m}}} \right)\nonumber \\
&\ge \left( {1 + m} \right)\left( { - pJ\left( {{v_0}} \right) + \frac{{p - 2}}{2}{B_2}\left\| {{v^{\frac{{1 + m}}{{2m}}}}\left( t \right)} \right\|_2^2 - \frac{{m(p - 1) - (q - 1)}}{{m + q - 1}}{{\left| \Omega  \right|}^{\frac{{2 - q}}{{1 + m}}}}\left\| {{v^{\frac{{1 + m}}{{2m}}}}\left( t \right)} \right\|_2^{\frac{{2\left( {m + q - 1} \right)}}{{1 + m}}}} \right)\nonumber \\
&\ge \frac{{\left( {p - 2} \right)\left( {1 + m} \right)}}{2}{B_2}\phi \left( t \right) - \frac{{\left[ {m(p - 1) - (q - 1)} \right]\left( {1 + m} \right)}}{{m + q - 1}}{\left| \Omega  \right|^{\frac{{2 - q}}{{1 + m}}}}{\phi ^{\frac{{m + q - 1}}{{1 + m}}}}\left( t \right).
\end{align}
Set \(Z(t) = \phi^{\frac{2 - q}{1 + m}}(t)\) as in Theorem \ref{The.4-1}, we obtain from \eqref{eq 4-7} that
\begin{align*}
Z'\left( t \right) &= \frac{{2 - q}}{{1 + m}}{\phi ^{^{\frac{{2 - q}}{{1 + m}} - 1}}}\left( t \right)\phi '\left( t \right)\\
&\ge \frac{{\left( {2 - q} \right)\left( {p - 2} \right)}}{2}B_2^{ - 1}Z\left( t \right) - \frac{{\left[ {m(p - 1) - (q - 1)} \right]\left( {1 + m} \right)}}{{m + q - 1}}{\left| \Omega  \right|^{\frac{{2 - q}}{{1 + m}}}}\\
&= {D_3}Z\left( t \right) - {D_4}.
\end{align*}
Solving this ordinary differential inequality yields
\begin{align}\label{eq 4-8}
\left\{ \begin{array}{l}
Z\left( t \right) \ge {D_4}D_3^{ - 1} + \left( {Z\left( 0 \right) - {D_4}D_3^{ - 1}} \right){e^{{D_3}t}},\quad {\rm{          0 <  }}t < {T_{\max }},\\
Z\left( t \right) = 0,\quad \quad \quad \quad \quad \quad \quad \quad \quad \quad \quad \quad \quad   {\rm{                                                       }}t \ge {T_{\max }}.
\end{array} \right.
\end{align}
Hence the conclusion of  Theorem 4.2 follows by \eqref{eq 4-8}.
\end{proof}
\begin{theorem}\label{The.4-3}
Assume that \(p \ge 2\), \(1 - m < q < 2\) and \(q - 1 \le m\left( {p - 1} \right)\). If \(\int_\Omega {v_0^{\frac{{1 + m}}{m}}dx}  > 0\) and \(J\left( {{v_0}} \right) < 0\), then the weak solution of problem \eqref{eq1.1} does not extinct in finite time.
 \end{theorem}
\begin{proof}
Due to the definition of \(\phi \left( t \right)\), combining \eqref{eq 2-3}, (\ref{eq 2-6})--(\ref{eq 2-7}) with the H\"{o}lder inequality,
similar to the calculation of \eqref{eq 4-7}, we have
\begin{align}\label{eq 4-9}
\phi '\left( t \right)&=\left( {1 + m} \right)\left( { - pJ\left( {v\left( t \right)} \right) + \frac{{p - 2}}{2}\left\| {\Delta v\left( t \right)} \right\|_2^2 + \frac{{\left( {q - 1} \right) - m\left( {p - 1} \right)}}{{m + q - 1}}\left\| {v\left( t \right)} \right\|_{\frac{{m + q - 1}}{m}}^{\frac{{m + q - 1}}{m}}} \right) \nonumber \\
&\ge \left( {1 + m} \right)\left( { - pJ\left( {{v_0}} \right) + \frac{{4mp}}{{{{\left( {1 + m} \right)}^2}}}\int_0^t {\left\| {{{\left( {{v^{\frac{{1 + m}}{{2m}}}}\left( \tau  \right)} \right)}_\tau }} \right\|} _2^2d\tau  + \frac{{\left( {q - 1} \right) - m\left( {p - 1} \right)}}{{m + q - 1}}\left\| {v\left( t \right)} \right\|_{\frac{{m + q - 1}}{m}}^{\frac{{m + q - 1}}{m}}} \right) \nonumber \\
&\ge  - p\left( {1 + m} \right)J\left( {{v_0}} \right) - \frac{{\left( {1 + m} \right)\left[ {m\left( {p - 1} \right) - \left( {q - 1} \right)} \right]}}{{m + q - 1}}\left\| {v\left( t \right)} \right\|_{\frac{{m + q - 1}}{m}}^{\frac{{m + q - 1}}{m}} \nonumber \\
&\ge - p\left( {1 + m} \right)J\left( {{v_0}} \right) - \frac{{\left( {1 + m} \right)\left[ {m\left( {p - 1} \right) - \left( {q - 1} \right)} \right]}}{{m + q - 1}}{\left| \Omega  \right|^{\frac{{1 + m}}{{2 - q}}}}{\phi ^{\frac{{m + q - 1}}{{1 + m}}}}\left( t \right).
\end{align}

\textbf{Case 1: } \( q - 1 < m(p - 1) \).

 We rewrite \eqref{eq 4-9} as
\begin{align}\label{eq 4-10}
\phi '\left( t \right) + {K_3}{\left( {\phi \left( t \right)} \right)^{\frac{{m + q - 1}}{{1 + m}}}} \ge  - p\left( {1 + m} \right)J\left( {{v_0}} \right),
\end{align}
where \({K_3} = \frac{{\left( {1 + m} \right)\left[ {m\left( {p - 1} \right) - \left( {q - 1} \right)} \right]}}{{m + q - 1}}{\left| \Omega  \right|^{\frac{{1 + m}}{{2 - q}}}} > 0\). Remembering that \\
\[\phi \left( 0 \right) = \int_\Omega  {v_0^{\frac{{1 + m}}{m}}dx}  > 0 \quad and \quad J\left( {{v_0}} \right) < 0.\]
Combining \eqref{eq 4-10} and Lemma 2.1 gives us that
\[\phi \left( t \right) \ge \min \left\{ {\left. {\phi \left( 0 \right),\quad {{\left( {\frac{{ - p\left( {1 + m} \right)J\left( {{v_0}} \right)}}{{{K_3}}}} \right)}^{\frac{{1 + m}}{{m + q - 1}}}}} \right\}} \right.\] for all \(t \in \left( {0, + \infty } \right)\),
which means that the weak solution \(v\left( t \right)\) of problem \eqref{eq1.1} does not extinct in finite time.

\textbf{Case 2: } \( q - 1 = m(p - 1) \).

From \eqref{eq 4-9}, it follows that
\begin{align}\label{eq 4-11}
\phi \left( t \right) \ge  - p\left( {1 + m} \right)J\left( {{v_0}} \right).
\end{align}
Integrating \eqref{eq 4-11} over the interval \(\left( {0,t} \right)\), we get
\[\phi \left( t \right) \ge \phi \left( 0 \right) - p\left( {1 + m} \right)J\left( {{v_0}} \right)t \quad \text{for all} \quad t \in \left( {0, + \infty } \right).\]
Considering that \(\phi \left( 0 \right) = \int_\Omega  {v_0^{\frac{{1 + m}}{m}}dx}  > 0\) and \(J\left( {{v_0}} \right) < 0\). Again as in \textbf{case 1}, this implies that \(\phi \left( t \right) \ge 0\), and hence the solution \(v\left( t \right)\) of problem \eqref{eq1.1} does not extinct in finite time.
The above two cases imply	\({\left\| {{v^{\frac{{1 + m}}{{2m}}}}\left( t \right)} \right\|_2} = \sqrt {\phi \left( t \right)}  > 0\) for all \(t \in \left( {0, + \infty } \right)\). Then, for any \(b > 1\), by the interpolation inequality, we obtain
\[{\left\| {{v^{\frac{{1 + m}}{{2m}}}}\left( t \right)} \right\|_2} \le \left\| {{v^{\frac{{1 + m}}{{2m}}}}\left( t \right)} \right\|_b^{\frac{1}{2}}\left\| {{v^{\frac{{1 + m}}{{2m}}}}\left( t \right)} \right\|_{\frac{b}{{b - 1}}}^{\frac{1}{2}},\]
which, combined with \({\left\| {{v^{\frac{{1 + m}}{{2m}}}}\left( t \right)} \right\|_2} > 0\), implies that for every \(b > 1\), there does not exist a \({T_{\max }} > 0\) such that
\[\mathop {\lim }\limits_{t \to {T_{\max }}} {\left\| {{v^{\frac{{1 + m}}{{2m}}}}\left( t \right)} \right\|_2} = 0.\]
This the result of Theorem 4.3 is proved.

\section*{Acknowledgements}		
This work is sponsored by the National Natural Science Foundation of China (No.12261053),
the project Science and Technology Project of Yunnan Province, Key Technology Projects in Yunnan Province (No.202302AF080003),
the Special Basic Cooperative Research Programs of Yunnan Provincial Undergraduate Universities Association (No.202301BA070001-002),
and the Scientific Research Fund of Education Department of Yunnan Province (No.2025Y1076).

\end{proof}
%%% ---------------------------------------------------%%% ---------------------------------------------------
\section*{Declaration of competing interest}
The authors declare that they have no known competing financial interests or personal relationships that could have appeared
to influence the work reported in this paper.
%%% ---------------------------------------------------%%% ---------------------------------------------------
\section*{Data availability}
Data sharing is not applicable to this article as no data sets were generated or analyzed during the current study.
%%% ---------------------------------------------------%%% ---------------------------------------------------
\section*{}

\end{document}